\documentclass[12pt]{amsart}
\usepackage{amsfonts}
\usepackage{amssymb}
\usepackage{graphicx}
\usepackage{xcolor}

\def\Z{{\mathbb Z}}

\def\D{{\mathbb D}}  
  
\def\R{{\mathbb R}}

\def\({\left(}       \def\){\right)}

\newtheorem{thm}{\sc Theorem}

\newtheorem{lem}[thm]{\sc Lemma}

\newtheorem{other}{\sc Theorem}              
\newenvironment{pf}{\noindent{\textit{Proof. }}}{$\Box$ }

\title[Lens-map dilatations and stable close-to-convexity]{Lens-map dilatations and stable close-to-convexity}

\author[R. Hernández]{Rodrigo Hern\'andez}
\address{Facultad de Ingenier\'{\i}a y Ciencias, Universidad Adolfo Ib\'a\~nez. Av. Padre Hurtado 750, Vi\~na del Mar, Chile.} \email{rodrigo.hernandez@uai.cl}

\author[M. J. Martín]{Mar\'{\i}a J. Mart\'{\i}n}
\address{Departamento de An\'alisis Matemático \& IMAULL, Universidad de La Laguna. Av.  Astrofísico Francisco Sánchez, s/n.  38200, La Laguna, Tenerife, Spain.} \email{maria.martin@ull.es}

\author[P. Rodríguez-Batista]{Patricia Rodríguez-Batista}
\address{IGEO (Universidad Complutense de Madrid - CSIC) \& Universidad Complutense de Madrid, Departamento de Física de la Tierra y Astrofísica.  C/ Doctor Severo Ochoa, 7. 28040, Madrid, Spain.} \email{p.rodriguez.batista@csic.es}

\date{\today}
\thanks{The first and second authors were supported by Grant PID2024-160185NB-I00 funded by MICIU/AEI/10.13039/501100011033 and by FEDER, UE. 
The third author is part of ForMovFluid MSCA-ND, funded by the European Union under Horizon (HORIZON-MSCA-DN-01-101168931)}
\begin{document}

\begin{abstract} 
Let $f=h+\overline g$ be an orientation-preserving
harmonic mapping in the unit disk with lens-map
dilatation $\ell_\gamma$, ${0<\gamma\leq1}$.
We prove that the condition
${{\rm Re}\,(1+zh''(z)/h'(z))\geq-(1+\gamma^2)/4}$
guarantees that $f$ is stable close-to-convex, recovering
a criterion of Bshouty and Lyzzaik for $\gamma=1$.
We also show that the constant ${-(1+\gamma^2)/4}$
cannot be replaced by any number smaller than
${-(1+\gamma)/4}$. In particular, for ${0<\gamma<1}$,
the weaker condition ${{\rm Re}\,(1+zh''(z)/h'(z))\geq-1/2}$
is no longer sufficient to guarantee stable
close-to-convexity.
\end{abstract}

\maketitle

\section*{Introduction}

A natural problem in the study of planar harmonic
mappings is to understand how their geometric properties
depend on the analytic part and the dilatation. In this paper, we explore this
relationship in the context of stable close-to-convexity,
focusing on the case where the dilatation is a lens-map.

\par\smallskip
Recall that a domain is convex if it contains the line
segment joining any two of its points, and close-to-convex
if its complement is a union of pairwise disjoint closed
half-lines. A univalent mapping is called convex or
close-to-convex if its image has the corresponding
property. Every convex mapping is close-to-convex,
but the converse is not true.

Our main tool is Kaplan's characterization of
close-to-convex analytic functions
(see also \cite{Dur-univ, Pom-univ}).

\begin{other}[Kaplan \cite{Kaplan}]\label{thm-Kaplan}
A locally univalent analytic function $\varphi$ in $\D$
is close-to-convex if and only if
\[
\int_{\theta_1}^{\theta_2}{\rm Re}\left(
1+re^{i\theta}
\frac{\varphi''(re^{i\theta})}{\varphi'(re^{i\theta})}
\right)d\theta>-\pi
\]
whenever $\theta_1<\theta_2<\theta_1+2\pi$
and $0<r<1$.
\end{other}

Every harmonic mapping in $\D$ can be written as
$f=h+\overline g$, with $h$ and $g$ analytic and
$g(0)=0$ (see \cite{Dur-Harm}).
By Lewy's theorem \cite{Lewy}, local univalence is
equivalent to the non-vanishing of the Jacobian
$J_f=|h'|^2-|g'|^2$.
If $J_f>0$, then $f$ is orientation-preserving and
its dilatation $\omega=g'/h'$ is an analytic self-map
of $\D$. We denote by $\mathcal H$ the class of such
mappings normalized by $h(0)=g(0)=0$ and $h'(0)=1$.

\par\smallskip
The interplay between the geometric properties of a
harmonic mapping and those of its analytic part has
been studied in various settings; see, for instance,
\cite{CH,Kalaj}.

\par\smallskip
Following \cite{HM-stable}, we say that $f$ is
\emph{stable close-to-convex} if $h-\lambda\overline g$
is close-to-convex for every $|\lambda|=1$.
This property is strictly stronger than
close-to-convexity, as the harmonic Koebe function
illustrates (see \cite{C-SS, Dur-Harm}).
The following characterization follows from
\cite[Lemma~5.15]{C-SS} and
\cite[Proposition~5.1]{HM-stable}.

\begin{other}\label{thm-stable}
A mapping $f=h+\overline g\in\mathcal H$ is stable
close-to-convex if and only if $F_\lambda=h-\lambda g$
is close-to-convex for every $|\lambda|=1$.
\end{other}

By the results in \cite{C-SS, HM-stable}, convexity
of $h-\varepsilon g$ for some $|\varepsilon|\leq1$
guarantees stable close-to-convexity of $f$.
In particular, convexity of $h$ suffices regardless
of the dilatation. When the dilatation is prescribed,
however, one may expect weaker assumptions on $h$
to suffice. A particularly interesting example
is provided by dilatations of the form
$\omega(z)=\mu z$, $|\mu|=1$.
In this case, the convexity of
$F_\varepsilon=h-\varepsilon g$ implies a lower bound
for ${\rm Re}\,(1+zh''/h')$. Indeed, since
$F_\varepsilon'=h'(1-\varepsilon\mu z)$, we have

\begin{align*}
{\rm Re}\left(1+z\frac{h''(z)}{h'(z)}\right)
&={\rm Re}\left(
1+z\frac{F_\varepsilon''(z)}{F_\varepsilon'(z)}
\right)
+{\rm Re}\left(
\frac{\varepsilon\mu z}{1-\varepsilon\mu z}
\right)\\
&\geq -\frac{|\varepsilon||z|}{1+|\varepsilon||z|}
>-\frac12.
\end{align*}
Thus,
\begin{equation}\label{eq-h}
{\rm Re}\left(1+z\frac{h''(z)}{h'(z)}\right)
>-\frac12,\qquad z\in\D.
\end{equation}

Remarkably, this necessary condition for the convexity
of $F_\varepsilon$ is sufficient for stable
close-to-convexity of $f$.
Bshouty and Lyzzaik \cite{BL} proved close-to-convexity
for $\mu=1$, settling a conjecture of Mocanu
\cite{Mocanu}. The stable version was subsequently
established in \cite{BP}.

\begin{other}[Bshouty--Lyzzaik \cite{BL};
see also \cite{BP}]\label{thm-BL}
Let $f=h+\overline g$ be harmonic in $\D$, with
$h'(0)\neq0$ and $g'(z)=\mu zh'(z)$ for some
$|\mu|=1$. If $h$ satisfies \eqref{eq-h}, then
$f$ is stable close-to-convex.
\end{other}

Related valency criteria for harmonic mappings with
dilatations given by finite Blaschke
products have also been established in
\cite{BL2,BLS}.

\par\smallskip
Our aim is to extend this criterion to harmonic mappings
with lens-map dilatations $\ell_\gamma$, $0<\gamma\leq1$.
These maps send $\D$ conformally onto lenses bounded
by two circular arcs meeting at $\pm1$ at an angle
$\gamma\pi$, with $\ell_1(z)=z$.
Lens-maps arise naturally as dilatations of extremal
mappings in affine and linear invariant families
of harmonic mappings \cite{CHM} and play a role in
the construction of generalized harmonic Koebe
functions \cite{FM}.
The criteria in \cite{BJJ,PK}, although closely related
to our problem, do not cover the case $0<\gamma<1$,
as discussed in Section~\ref{sec-related}.

\par\smallskip
Our main results (Theorems~\ref{thm-lensctc}
and~\ref{thm-lower}) show that the condition
\[
{\rm Re}\left(1+z\frac{h''(z)}{h'(z)}\right)
\geq-\frac{1+\gamma^2}{4},\qquad z\in\D,
\]
guarantees stable close-to-convexity of harmonic
mappings with dilatation $\ell_\gamma$.
We also show that the constant $-(1+\gamma^2)/4$
cannot be replaced by any number smaller than
$-(1+\gamma)/4$. In particular, for $0<\gamma<1$,
the condition \eqref{eq-h} is no longer sufficient
to guarantee stable close-to-convexity.

\par\smallskip
The paper is organized as follows. Section~\ref{sec-background} collects the necessary
background and discusses related criteria.
Section~\ref{sec-proofs} contains the main results and the proofs,
whose key ingredient is the control of the variation
of the argument of $1-\lambda\ell_\gamma$ along
circular arcs.

\section{Background}\label{sec-background}

\subsection{Convex analytic functions of order $\alpha$}

For $\alpha<1$, let $\mathcal K(\alpha)$ denote the
class of locally univalent analytic functions $\varphi$
in $\D$, normalized by $\varphi(0)=0$ and
$\varphi'(0)=1$, and satisfying
\[
{\rm Re}\left(1+z\frac{\varphi''(z)}{\varphi'(z)}\right)
\geq\alpha,\qquad z\in\D.
\]
Since the expression on the left is harmonic and
equals $1$ at the origin, the minimum principle
shows that the inequality is necessarily strict.
The same argument shows that $\mathcal K(1)$ would
consist only of the identity mapping.

\par\smallskip
For $0\leq\alpha<1$, these are the classes of convex
functions of order $\alpha$ introduced by Robertson
\cite{Robertson-Ca}. Indeed, the curvature of the image
of the circle $|z|=r$ at $\varphi(z)$ equals
\[
\frac{1}{r|\varphi'(z)|}
{\rm Re}\left(1+z\frac{\varphi''(z)}{\varphi'(z)}\right),
\]
and is therefore greater than $\alpha/(r|\varphi'(z)|)$.
In particular, $\varphi$ is univalent and
$\varphi(\D)$ is convex.

\par\smallskip
For $\alpha<0$, the curvature may be negative and
convexity is no longer guaranteed. Nevertheless,
for $\alpha\geq-1/2$, every function in
$\mathcal K(\alpha)$ is univalent and maps $\D$
onto a domain convex in some direction
\cite{Umezawa}, and is hence close-to-convex.
We refer to \cite{MLP} and the references therein
for further properties of $\mathcal K(-1/2)$.

\par\smallskip
The bound $\alpha=-1/2$ is sharp even for univalence.
Indeed, the function
\begin{equation}\label{eq-psialpha}
\psi_\alpha(z)=\frac{1-(1-z)^{2\alpha-1}}{2\alpha-1},
\qquad \alpha<1,\quad \alpha\neq1/2,
\end{equation}
belongs to $\mathcal K(\alpha)$, since
\begin{equation}\label{eq-psialphaproperty}
1+z\frac{\psi_\alpha''(z)}{\psi_\alpha'(z)}
=\alpha+(1-\alpha)\frac{1+z}{1-z},
\qquad z\in\D.
\end{equation}
Moreover, the infimum of the real part of this
expression over $\D$ is precisely $\alpha$. Thus, $\psi_\alpha\notin\mathcal K(\alpha+\varepsilon)$
for any $\varepsilon>0$.
If $\alpha<-1/2$, then $|2\alpha-1|>2$, so the
power function $(1-z)^{2\alpha-1}$ is not univalent
in $\D$, and neither is $\psi_\alpha$.

\par\smallskip
We seek conditions of the form $h\in\mathcal K(\alpha)$
that guarantee stable close-to-convexity of
$f=h+\overline g$ for a prescribed dilatation.
Since stable close-to-convexity implies
close-to-convexity of $h$, no such condition can
suffice for $\alpha<-1/2$. On the other hand,
$h\in\mathcal K(0)$ suffices regardless of the
dilatation. Thus, the relevant range is
$-1/2\leq\alpha<0$.

\subsection{Lens-maps}\label{sec-lens}
For $0<\gamma\leq1$, define
\begin{equation}\label{eq-p}
p_\gamma(z)=\left(\frac{1+z}{1-z}\right)^\gamma,
\qquad z\in\D,
\end{equation}
where the power is taken using the principal branch of the argument.
A \emph{lens-map} is a function of the form
\begin{equation}\label{eq-lens}
\ell_\gamma(z)=\frac{p_\gamma(z)-1}{p_\gamma(z)+1},
\qquad z\in\D.
\end{equation}
Each lens-map is a convex univalent function fixing
the origin, with $\ell_1(z)=z$. The image of $\D$
under $\ell_\gamma$ is a lens symmetric with respect
to the real axis, bounded by two circular arcs
meeting at $\pm1$ at an angle $\gamma\pi$.
Moreover, $\ell_\gamma$ extends continuously to
$\overline{\D}$, with $\ell_\gamma(\pm1)=\pm1$. A straightforward calculation yields the following identities.

\begin{lem}\label{lem-lens}
Let $\lambda\neq1$ be a complex number of modulus one.
Then
\begin{equation}\label{eq-lem-lens}
\frac{1}{1-\lambda}\left(1-\lambda\ell_\gamma(z)\right)
=\frac{p_\gamma(z)+i\tau}{p_\gamma(z)+1},
\end{equation}
where $\tau=2{\rm Im}\,\lambda/|1-\lambda|^2$.
For $\lambda=1$,
\begin{equation}\label{eq-lem-lens2}
1-\ell_\gamma(z)=\frac{2}{p_\gamma(z)+1}.
\end{equation}
\end{lem}

\subsection{Related criteria}\label{sec-related}

Several criteria for close-to-convexity of harmonic mappings
in the literature combine the assumption
$h\in\mathcal K(\alpha)$ with a condition on the dilatation.
We discuss two such criteria and explain why they do not
yield the desired conclusions for lens-map dilatations
with $0<\gamma<1$.

\par\smallskip
Bshouty, Joshi and Joshi \cite[Theorem~4]{BJJ} proved
that if $h\in\mathcal K(\alpha)$ for some
$-1/2<\alpha\leq0$ and
\[
|\omega(z)|<\cos(\pi|\alpha|),\qquad z\in\D,
\]
then $f$ is close-to-convex. Since
$\sup_{\D}|\ell_\gamma|=1$, this condition on the
dilatation fails for every $\alpha<0$.

\par\smallskip
A criterion more closely related to our results is due
to Ponnusamy and Kaliraj \cite{PK}. They proved that
$f$ is stable close-to-convex if
$h\in\mathcal K(-1/2)$, $\omega(0)=0$, and
\begin{equation}\label{eq-second}
{\rm Re}\left(\frac{\lambda z\omega'(z)}
{1-\lambda\omega(z)}\right)>-\frac12,
\qquad |\lambda|=1,\quad z\in\D.
\end{equation}
Although this criterion in \cite{PK} includes Theorem~\ref{thm-BL},
the condition \eqref{eq-second} is not satisfied by
lens-maps with $0<\gamma<1$. Indeed, even for
$\lambda=1$ we have
\[
\inf_{z\in\D}{\rm Re}\left(
\frac{z\ell_\gamma'(z)}{1-\ell_\gamma(z)}
\right)=-\infty,
\]
as can be seen by letting $z$ tend to $-1$ along
the real axis.

\section{Main results}\label{sec-proofs}

Our first result provides a sufficient condition for
stable close-to-convexity in terms of the parameter
$\gamma$ of the lens-map dilatation. Notice that the corresponding statement for $\gamma=1$ follows from
Theorem~\ref{thm-BL}.

\begin{thm}\label{thm-lensctc}
Let $f=h+\overline g\in\mathcal H$ have dilatation
$\ell_\gamma$, where $0<\gamma<1$.
If $h\in\mathcal K(\alpha)$ for some
$\alpha\geq-(1+\gamma^2)/4$, then $f$ is stable
close-to-convex.
\end{thm}

 A natural question is how far the
bound on $\alpha$ in Theorem~\ref{thm-lensctc} can be
improved. To this end, let $\alpha^*(\gamma)$ denote
the infimum of all $\alpha$ for which every harmonic
mapping $f=h+\overline g\in\mathcal H$ with
$h\in\mathcal K(\alpha)$ and dilatation $\ell_\gamma$
is stable close-to-convex.
Theorem~\ref{thm-lensctc} provides an upper bound
for $\alpha^*(\gamma)$, while the following result
gives a complementary lower bound.

\begin{thm}\label{thm-lower}
Let $0<\gamma<1$ and
$\alpha<-(1+\gamma)/4$.
Then there exists $f=h+\overline g\in\mathcal H$
with dilatation $\ell_\gamma$ and
$h\in\mathcal K(\alpha)$ which is not stable
close-to-convex. Therefore,
\begin{equation}\label{eq-estrella}
-\frac{1+\gamma}{4}
\leq\alpha^*(\gamma)
\leq-\frac{1+\gamma^2}{4},
\qquad 0<\gamma\leq\color{black}1.
\end{equation}
\end{thm}

\par\smallskip
Theorem~\ref{thm-lower} shows that the condition
$h\in\mathcal K(-1/2)$ in Theorem~\ref{thm-BL}
does not guarantee stable close-to-convexity
for any lens-map dilatation $\ell_\gamma$ with
$0<\gamma<1$.

\par\smallskip
It is worth noting that for $\gamma=0$, we have $\ell_0\equiv0$, so
the problem reduces to the analytic case, for which the optimal constant is $-1/2$.
Thus, using \eqref{eq-estrella}, we get
\[
-\frac 14=\lim_{\gamma\to0^+}\alpha^*(\gamma)
\neq\alpha^*(0)=-\frac12,
\]
so that $\alpha^*$ is discontinuous at $\gamma=0$. This phenomenon reflects the nonuniform
convergence of the lens-maps: although
$\ell_\gamma\to0$ locally uniformly in $\D$
as $\gamma\to0^+$, the boundary values
$\ell_\gamma(\pm1)=\pm1$ persist for every
$\gamma>0$.

\par\smallskip
The boundary behavior of the lens-map dilatation
is also central to the proofs of our main results.
The starting point is an integral formulation of
Kaplan's criterion that separates the contributions
of the analytic part and the dilatation.
Throughout the proofs, we fix $0<\gamma<1$ and
set $\beta=\gamma\pi/2$. We use the principal branch
of the argument and define the logarithm and complex powers accordingly.

\subsection{Reduction to an argument estimate}

Let $f=h+\overline g\in\mathcal H$ have dilatation
$\ell_\gamma$. By Theorem~\ref{thm-stable}, the stable
close-to-convexity of $f$ is equivalent to the
close-to-convexity of the analytic functions
$F_\lambda=h-\lambda g$, $|\lambda|=1$.
Since $F_\lambda'=h'(1-\lambda\ell_\gamma)$, we have
\[
1+z\frac{F_\lambda''(z)}{F_\lambda'(z)}
=
1+z\frac{h''(z)}{h'(z)}
+z\frac{d}{dz}\log(1-\lambda\ell_\gamma(z)).
\]
This identity separates the contributions of the
analytic part and the dilatation to the expression
in Kaplan's criterion. The real part of the first
term is controlled by the assumption
$h\in\mathcal K(\alpha)$, whereas the second term,
which is independent of $h$, can be handled by
studying the argument of $1-\lambda\ell_\gamma$.

Set $A_\lambda(z)={\rm Arg}(1-\lambda\ell_\gamma(z))$.
Since ${\rm Re}\,(1-\lambda\ell_\gamma)>0$,
the function $A_\lambda$ is harmonic in $\D$ and
takes values in $(-\pi/2,\pi/2)$.
For $z=re^{i\theta}$, we have
\[
{\rm Re}\left(
z\frac{d}{dz}\log(1-\lambda\ell_\gamma(z))
\right)
=
\frac{\partial}{\partial\theta}
A_\lambda(re^{i\theta}).
\]
Thus, for $0<r<1$ and
$\theta_1<\theta_2<\theta_1+2\pi$, we define
\begin{align}
I_\lambda &=\int_{\theta_1}^{\theta_2}
{\rm Re}\left(
1+re^{i\theta}
\frac{F_\lambda''(re^{i\theta})}
{F_\lambda'(re^{i\theta})}
\right)d\theta \nonumber\\
&=\int_{\theta_1}^{\theta_2}
{\rm Re}\left(
1+re^{i\theta}
\frac{h''(re^{i\theta})}{h'(re^{i\theta})}
\right)d\theta
+A_\lambda(re^{i\theta_2})
-A_\lambda(re^{i\theta_1}).
\label{eq-Kaplan-identitysec3}
\end{align}
In particular, if $h\in\mathcal K(\alpha)$, then
\begin{equation}\label{eq-mainK}
I_\lambda>
\alpha(\theta_2-\theta_1)
+A_\lambda(re^{i\theta_2})
-A_\lambda(re^{i\theta_1}).
\end{equation}

By Kaplan's criterion (Theorem~\ref{thm-Kaplan}),
to establish stable close-to-convexity it suffices
to show that the right-hand side of
\eqref{eq-mainK} is at least $-\pi$.
The problem is thus reduced to obtaining a lower
bound for the variation of $A_\lambda$ along
circular arcs, uniformly in $|\lambda|=1$.

\subsection{Boundary argument estimates}
\label{sec-boundary}

Let us use $b_\lambda$ to denote the $2\pi$-periodic boundary
function of the bounded harmonic function
$A_\lambda={\rm Arg}(1-\lambda\ell_\gamma)$, obtained
by taking radial limits.
Since the lens-map $\ell_\gamma$ defined in
\eqref{eq-lens} extends continuously to
$\overline\D$ and $|\ell_\gamma(e^{it})|<1$ for
$e^{it}\neq\pm1$, the function $b_\lambda$ is
continuous except possibly at
$t\equiv0\pmod{2\pi}$ when $\lambda=1$,
or at $t\equiv\pi\pmod{2\pi}$ when $\lambda=-1$.

\par\smallskip
To estimate the variation of $b_\lambda$ along
circular arcs, it is convenient to separate off
a linear term. We thus introduce the modified
boundary function
\begin{equation}\label{eq-B}
B_\lambda(t)=b_\lambda(t)-\frac{\gamma t}{2},
\qquad t\in\R.
\end{equation}
By the periodicity of $b_\lambda$, we have
$B_\lambda(t+2\pi)=B_\lambda(t)-\gamma\pi$.

\par\smallskip
Our aim is to obtain a lower bound for
$B_\lambda(x)-B_\lambda(y)$ whenever
$0<x-y<2\pi$, uniformly in $|\lambda|=1$.
This will in turn allow us to estimate the
difference
$A_\lambda(re^{i\theta_2})-A_\lambda(re^{i\theta_1})$
in \eqref{eq-mainK}.
To this end, we decompose $B_\lambda$ into two
terms, up to an additive constant, and estimate
their variations separately. One of these terms
is independent of $\lambda$ and can be expressed
in terms of the auxiliary function
\begin{equation}\label{eq-q}
q_\gamma(c)=\gamma\,{\rm Arg}(1+ic)
-{\rm Arg}\left(1+(ic)^\gamma\right),
\qquad c\in\R.
\end{equation}
The contribution of $q_\gamma$ to the variation
of $B_\lambda$ will be controlled by the following
uniform estimate.

\begin{lem}\label{lem-q}
For every $c\in\R$,
\[
|q_\gamma(c)|
\leq\frac{\gamma(1-\gamma)\pi}{4}.
\]
\end{lem}

\begin{pf}
It follows directly from \eqref{eq-q} that
$q_\gamma$ is odd, so it suffices to consider $c>0$.
Setting $Q(u)=q_\gamma(e^u)$, $u\in\R$, and recalling
that $\beta=\gamma\pi/2$, we have
\[
Q(u)=\gamma\arctan e^u
-{\rm Arg}\left(1+e^{\gamma u+i\beta}\right).
\]
The identity $1+e^{i\beta}=2\cos(\beta/2)e^{i\beta/2}$,
with $0<\beta<\pi/2$, yields $Q(0)=0$.
Direct differentiation gives
\[
Q'(u)=\frac{\gamma}{2}
\left(
\frac{1}{\cosh u}
-\frac{\sin\beta}{\cosh(\gamma u)+\cos\beta}
\right),
\]
which shows that $Q'$ is even. Together with
$Q(0)=0$, this implies that $Q$ is odd.
We may therefore restrict our attention to $u\geq0$.

\par\smallskip
Using the inequality $\cosh(\gamma u)\leq\cosh u$,
we obtain $Q'(u)\leq\frac{\gamma}{2}\kappa(u)$, where
\[
\kappa(u)=\frac{1}{\cosh u}
-\frac{\sin\beta}{\cosh u+\cos\beta}
\geq0.
\]
The substitution $v=\tanh(u/2)$ gives
\[
\int_0^\infty
\frac{\sin\beta}{\cosh u+\cos\beta}\,du
=\beta.
\]
Hence
\[
\int_0^\infty\kappa(u)\,du
=\frac{\pi}{2}-\beta
=\frac{(1-\gamma)\pi}{2}.
\]

\par\smallskip
As $u\to+\infty$, we have
${\rm Arg}\left(1+e^{\gamma u+i\beta}\right)
={\rm Arg}\left(e^{-\gamma u}+e^{i\beta}\right)
\to\beta$.
Therefore,
$\lim_{u\to+\infty}Q(u)=\gamma\pi/2-\beta=0$.
Combining this with $Q(0)=0$ and the above estimate
for $Q'$, we obtain, for $u\geq0$,
\begin{align*}
Q(u)&=\int_0^u Q'(s)\,ds
\leq\frac{\gamma(1-\gamma)\pi}{4},\\
Q(u)&=-\int_u^\infty Q'(s)\,ds
\geq-\frac{\gamma(1-\gamma)\pi}{4}.
\end{align*}
Thus, $|Q(u)|\leq\gamma(1-\gamma)\pi/4$
for all $u\geq0$, which proves the result.
\end{pf}

\par\smallskip

Our next step is to express $B_\lambda$ in
\eqref{eq-B} in terms of the function $q_\gamma$
in \eqref{eq-q} and another argument function
whose variation can be controlled geometrically. 

\par\smallskip
Whenever the dependence on $\gamma$ is clear from
the context, we omit the subscript and denote the
boundary values of the function $p_\gamma$ in
\eqref{eq-p} by $p(t)=p_\gamma(e^{it})$, $0<t<2\pi$.
Writing
\begin{equation}\label{eq-zeta}
\zeta(t)=\frac{1+e^{it}}{1-e^{it}}
=i\cot\frac t2,
\end{equation}
we have $p(t)=\zeta(t)^\gamma$, and hence
\begin{equation}\label{eq-pcases}
p(t)=
\begin{cases}
\cot^\gamma(t/2)e^{i\beta},
&0<t<\pi,\\
0,&t=\pi,\\
|\cot(t/2)|^\gamma e^{-i\beta},
&\pi<t<2\pi.
\end{cases}
\end{equation}

\begin{lem}\label{lem-boundary}
Let $|\lambda|=1$ 
and $0<t<2\pi$.
For $\lambda=1$, the identity
$B_1(t)=-\beta+q_\gamma(\cot(t/2))$ holds,
while for $\lambda\neq1$, except when
$\lambda=-1$ and $t=\pi$, we have
\begin{equation}\label{eq-B-lambda}
B_\lambda(t)=C_\lambda
+{\rm Arg}(p(t)+i\tau)
+q_\gamma(\cot(t/2)),
\end{equation}
where $C_\lambda={\rm Arg}(1-\lambda)-\beta$
and $\tau=2\,{\rm Im}\,\lambda/|1-\lambda|^2$.
\end{lem}

\begin{pf}
For $0<t<2\pi$, the identity
$$
1+\zeta(t)=1+i\cot\frac t2
=\frac{e^{i(\pi/2-t/2)}}{\sin(t/2)},
$$
which follows from \eqref{eq-zeta}, gives
${\rm Arg}(1+\zeta(t))=\pi/2-t/2$. Hence
\begin{equation}\label{eq-aux1-lema5}
\gamma\,{\rm Arg}(1+\zeta(t))
=\beta-\frac{\gamma t}{2}.
\end{equation}
For $c=\cot(t/2)$, the definition of $q_\gamma$
in \eqref{eq-q}, together with \eqref{eq-aux1-lema5},
yields
\begin{equation}\label{eq-q-boundary}
-{\rm Arg}(1+p(t))-\frac{\gamma t}{2}
=q_\gamma(\cot(t/2))-\beta.
\end{equation}

For $\lambda=1$, the identity \eqref{eq-lem-lens2}
reduces on the boundary to
\[
1-\ell_\gamma(e^{it})=\frac{2}{1+p(t)},
\]
so that $b_1(t)=-{\rm Arg}(1+p(t))$.
The first assertion now follows from \eqref{eq-B}
and \eqref{eq-q-boundary}.

\par\smallskip
Suppose now that $\lambda\neq1$.
By \eqref{eq-pcases}, ${\rm Re}\,p(t)>0$
for $t\neq\pi$, whereas $p(\pi)=0$.
Thus, $p(t)+i\tau$ vanishes only when $t=\pi$
and $\tau=0$, that is, when $\lambda=-1$ and $t=\pi$.
In all other cases, \eqref{eq-lem-lens} gives
\[
1-\lambda\ell_\gamma(e^{it})
=(1-\lambda)\frac{p(t)+i\tau}{p(t)+1},
\]
and therefore
\begin{equation}\label{eq-b-lem6}
b_\lambda(t)
={\rm Arg}(1-\lambda)
+{\rm Arg}(p(t)+i\tau)
-{\rm Arg}(1+p(t)).
\end{equation}
Indeed, the two sides of \eqref{eq-b-lem6}
agree modulo $2\pi$ by the properties of the argument.
Since ${\rm Re}\,p(t)\geq0$, the right-hand side
belongs to $(-3\pi/2,3\pi/2)$, whereas
$b_\lambda(t)\in(-\pi/2,\pi/2)$.
Their difference thus lies in $(-2\pi,2\pi)$
and must be zero.

\par\smallskip
Combining \eqref{eq-b-lem6} with \eqref{eq-B}
and \eqref{eq-q-boundary} completes the proof.
\end{pf}

\par\smallskip
The representation in Lemma~\ref{lem-boundary}
allows us to separate the variation of $B_\lambda$
into two contributions. To estimate each of them,
we first extend the corresponding functions to $\R$.

\par\smallskip
Recall from the proof of Lemma~\ref{lem-q} that
$Q(u)=q_\gamma(e^u)\to0$ as $u\to+\infty$.
Since $q_\gamma$ is odd, it follows that
$q_\gamma(c)\to0$ as $c\to\pm\infty$.
Therefore, the function $q_\gamma(\cot(t/2))$
admits a continuous $2\pi$-periodic extension
$\widetilde q$ to $\R$, defined by
$$
\widetilde q(t)=
\begin{cases}
q_\gamma(\cot(t/2)),&t\notin2\pi\Z,\\
0,&t\in2\pi\Z.
\end{cases}
$$
Lemma~\ref{lem-q} then yields
\begin{equation}\label{eq-dropq}
\widetilde q(y)-\widetilde q(x)
\leq|\widetilde q(y)|+|\widetilde q(x)|
\leq\frac{\gamma(1-\gamma)\pi}{2},
\qquad x,y\in\R.
\end{equation}

Setting $C_1=-\beta$ and taking $C_\lambda$ for
$\lambda\neq1$ as in Lemma~\ref{lem-boundary},
we define
\begin{equation}\label{eq-E-extension}
\widetilde E_\lambda(t)
=B_\lambda(t)-C_\lambda-\widetilde q(t),
\qquad t\in\R.
\end{equation}

By Lemma~\ref{lem-boundary}, in particular
\eqref{eq-B-lambda} for $\lambda\neq1$,
this function agrees on $(0,2\pi)$ with
$$
E_\lambda(t)=
\begin{cases}
0,&\lambda=1,\\
{\rm Arg}(p(t)+i\tau),&\lambda\neq1,
\end{cases}
$$
except when $\lambda=-1$ and $t=\pi$.
Here, for $\lambda\neq1$, 
$\tau=2\,{\rm Im}\,\lambda/|1-\lambda|^2$.
The continuity of $\widetilde q$ ensures that
$\widetilde E_\lambda$ and $B_\lambda$ have
the same points of discontinuity. Moreover, by the relation
$B_\lambda(t+2\pi)=B_\lambda(t)-\gamma\pi$
and the periodicity of $\widetilde q$,
\begin{equation}\label{eq-E-periodicity}
\widetilde E_\lambda(t+2\pi)
=\widetilde E_\lambda(t)-2\beta,
\qquad t\in\R.
\end{equation}

\par\smallskip
As we shall see in the proof of Lemma~\ref{lem-drop},
it suffices to examine the behavior of
$\widetilde E_\lambda$ when ${\rm Im}\,\lambda\geq0$.
For $\lambda=1$, the function $\widetilde E_1$
vanishes on $(0,2\pi)$ and, by
\eqref{eq-E-periodicity},
$$
\widetilde E_1(t)=-2k\beta,
\qquad 2k\pi<t<2(k+1)\pi,\quad k\in\Z.
$$
Thus, $\widetilde E_1$ is a step function with
downward jumps of size $2\beta$ at integer
multiples of $2\pi$.

For $\lambda\neq1$ and ${\rm Im}\,\lambda\geq0$,
we have $\tau\geq0$.
Setting $R(t)=|\cot(t/2)|^\gamma$,
the expression for $p(t)$ in \eqref{eq-pcases}
yields
$$
E_\lambda(t)=
\begin{cases}
\displaystyle
\arctan\left(\tan\beta+
\frac{\tau}{R(t)\cos\beta}\right),
&0<t<\pi,\\[8pt]
\displaystyle
\arctan\left(-\tan\beta+
\frac{\tau}{R(t)\cos\beta}\right),
&\pi<t<2\pi.
\end{cases}
$$

Clearly, $E_\lambda$ is continuous on
$(0,2\pi)\setminus\{\pi\}$, with values in
$[\beta,\pi/2)$ on $(0,\pi)$ and in
$[-\beta,\pi/2)$ on $(\pi,2\pi)$.
Moreover, since $R$ is strictly decreasing
on $(0,\pi)$ and strictly increasing on $(\pi,2\pi)$,
it follows that $E_\lambda$ is non-decreasing
on $(0,\pi)$ and non-increasing on $(\pi,2\pi)$.

\par\smallskip
At $t=\pi$, we have $p(\pi)=0$.
If $\tau>0$, the continuity of $p$ at $\pi$ implies
that $E_\lambda$ is continuous at $\pi$, with
$E_\lambda(\pi)={\rm Arg}(i\tau)=\pi/2$.
If $\tau=0$ (that is, $\lambda=-1$), the
above expressions reduce to
$$
E_{-1}(t)=
\begin{cases}
\beta,&0<t<\pi,\\
-\beta,&\pi<t<2\pi,
\end{cases}
$$
so that $\widetilde E_{-1}$ has a downward jump
of size $2\beta$ at $\pi$.
Thus, for $\tau>0$, the function $E_\lambda$
is continuous on $(0,2\pi)$, non-decreasing on
$(0,\pi]$ and non-increasing on $[\pi,2\pi)$,
attaining its maximum $\pi/2$ at $\pi$.
For $\lambda=-1$, the only discontinuity of
$\widetilde E_{-1}$ in $(0,2\pi)$ occurs at $\pi$.

\par\smallskip
We now examine the behavior at the endpoints
of $(0,2\pi)$, still assuming that $\lambda\neq1$.
As $R(t)\to+\infty$ when
$t\to0^+$ or $t\to2\pi^-$, we obtain
$$
\lim_{t\to0^+}E_\lambda(t)=\beta
\qquad\text{and}\qquad
\lim_{t\to2\pi^-}E_\lambda(t)=-\beta.
$$
Since $\ell_\gamma$ is continuous on $\overline\D$
and $1-\lambda\ell_\gamma(1)=1-\lambda\neq0$,
the function $b_\lambda$ is continuous at integer
multiples of $2\pi$, and hence so are $B_\lambda$
and $\widetilde E_\lambda$.
Therefore, $\widetilde E_\lambda(0)=\beta$
and $\widetilde E_\lambda(2\pi)=-\beta$.
By continuity at the endpoints, $\widetilde E_\lambda$
is non-decreasing on $[0,\pi)$ and non-increasing
on $(\pi,2\pi]$. Moreover, the bounds obtained
on each of these intervals, together with the
value at $\pi$ when $\tau>0$, yield
\begin{equation}\label{eq-E-bounds}
\begin{cases}
-\beta\leq\widetilde E_\lambda(t)
\leq\frac{\pi}{2}, \quad 0\leq t\leq2\pi,\\
\, \, \, \, \beta\leq\widetilde E_\lambda(t)
\leq\frac{\pi}{2},\,  \quad 0\leq t\leq\pi.
\end{cases}
\end{equation}
at every point of continuity of $\widetilde E_\lambda$
in the indicated intervals, whenever $\lambda\neq1$
and ${\rm Im}\,\lambda\geq0$.

\par\smallskip
We can now control the decrease of $B_\lambda$
over intervals of length less than $2\pi$.
The following lemma provides the key estimate
in the proof of Theorem~\ref{thm-lensctc}.

\begin{lem}\label{lem-drop}
Let $|\lambda|=1$ and let $x,y\in\R$ be such that
$0<x-y<2\pi$. If $B_\lambda$ is continuous at
both $x$ and $y$, then
\begin{equation}\label{eq-drop}
B_\lambda(x)-B_\lambda(y)
\geq-\pi+\frac{\pi}{2}(1-\gamma)^2.
\end{equation}
\end{lem}

\begin{pf}
Since $\ell_\gamma(\overline z)
=\overline{\ell_\gamma(z)}$, we have
$A_\lambda(\overline z)=-A_{\overline\lambda}(z)$.
Taking radial limits and using the definition
of $B_\lambda$ in \eqref{eq-B}, we obtain
$$
B_\lambda(2\pi-t)
=-B_{\overline\lambda}(t)-\gamma\pi.
$$
Therefore,
$
B_\lambda(x)-B_\lambda(y)
=B_{\overline\lambda}(2\pi-y)
-B_{\overline\lambda}(2\pi-x).
$
The transformation
$$
(\lambda,x,y)\mapsto
(\overline\lambda,2\pi-y,2\pi-x)
$$
thus preserves the difference $B_\lambda(x)-B_\lambda(y)$
as well as the hypotheses of the lemma. Indeed,
$(2\pi-y)-(2\pi-x)=x-y$, and the continuity
of $B_\lambda$ at $x$ and $y$ implies that of
$B_{\overline\lambda}$ at $2\pi-x$ and $2\pi-y$,
respectively.
Hence, we may assume that
${\rm Im}\,\lambda\geq0$,  that is, $\tau \ge 0$.
This is precisely what yields the monotonicity of $\widetilde{E}_\lambda$ on
$[0,\pi)$ and $(\pi,2\pi]$ and the bounds in~\eqref{eq-E-bounds}, which are used below.

\par\smallskip
By \eqref{eq-E-extension} and \eqref{eq-dropq},
$$
\begin{aligned}
B_\lambda(y)-B_\lambda(x)
&=\widetilde E_\lambda(y)-\widetilde E_\lambda(x)
+\widetilde q(y)-\widetilde q(x)\\
&\leq\widetilde E_\lambda(y)-\widetilde E_\lambda(x)
+\frac{\gamma(1-\gamma)\pi}{2}.
\end{aligned}
$$

Recall that $B_\lambda$ and $\widetilde E_\lambda$
have the same points of continuity.
It therefore suffices to prove that
\begin{equation}\label{eq-dropE}
\widetilde E_\lambda(y)-\widetilde E_\lambda(x)
\leq\frac{\pi}{2}+\beta
\end{equation}
whenever $0<x-y<2\pi$ and $\widetilde E_\lambda$
is continuous at both $x$ and $y$.

\par\smallskip
For $\lambda=1$, the continuity of $\widetilde E_1$
at $x$ and $y$, together with the condition
$0<x-y<2\pi$, ensures that $x$ and $y$ belong
either to the same interval where $\widetilde E_1$
is constant or to two consecutive such intervals.
In the first case, the difference
$\widetilde E_1(y)-\widetilde E_1(x)$ is zero,
while in the second it is equal to $2\beta$.
Thus, since $\beta<\pi/2$,
$$
\widetilde E_1(y)-\widetilde E_1(x)
\leq2\beta\leq\frac{\pi}{2}+\beta,
$$
which proves \eqref{eq-dropE} and hence the lemma for the case $\lambda=1$.

\par\smallskip
Suppose now that $\lambda\neq1$.
By \eqref{eq-E-periodicity}, translating $x$ and $y$ by the same
integer multiple of $2\pi$ preserves both
the difference in \eqref{eq-dropE} and
the hypotheses under which it is to be proved.
We may therefore assume that $0<y\leq2\pi$.

If $x\leq2\pi$, then $0<y<x\leq2\pi$.
Applying \eqref{eq-E-bounds} at the two points
of continuity $x$ and $y$, we obtain
$$
\widetilde E_\lambda(y)-\widetilde E_\lambda(x)
\leq\frac{\pi}{2}+\beta.
$$

If $x>2\pi$, set $x'=x-2\pi$.
Then $0<x'<y\leq2\pi$ and, by
\eqref{eq-E-periodicity},
$$
\widetilde E_\lambda(x)
=\widetilde E_\lambda(x')-2\beta.
$$
The same relation ensures that $\widetilde E_\lambda$
is continuous at $x'$. We distinguish two cases.

\smallskip
\noindent
{\it Case 1: $x'\leq\pi$.}
Applying \eqref{eq-E-bounds} at the point
of continuity $x'\in(0,\pi]$, we obtain
$\widetilde E_\lambda(x')\geq\beta$, so that
$$
\widetilde E_\lambda(x)
=\widetilde E_\lambda(x')-2\beta\geq-\beta.
$$
On the other hand, \eqref{eq-E-bounds} gives
$\widetilde E_\lambda(y)\leq\pi/2$, and hence
$$
\widetilde E_\lambda(y)-\widetilde E_\lambda(x)
\leq\frac{\pi}{2}+\beta.
$$

\smallskip
\noindent
{\it Case 2: $x'>\pi$.}
Since $\pi<x'<y\leq2\pi$ and
$\widetilde E_\lambda$ is non-increasing
on $(\pi,2\pi]$, it follows that
$\widetilde E_\lambda(y)\leq\widetilde E_\lambda(x')$.
Therefore,
$$
\widetilde E_\lambda(y)-\widetilde E_\lambda(x)
=\widetilde E_\lambda(y)-\widetilde E_\lambda(x')
+2\beta\leq2\beta\leq\frac{\pi}{2}+\beta.
$$
This establishes \eqref{eq-dropE} in all cases
and hence proves \eqref{eq-drop}.
\end{pf}

\subsection{Proof of Theorem~\ref{thm-lensctc}}

The Poisson representation of $A_\lambda$ allows us
to transfer the boundary estimate in
Lemma~\ref{lem-drop} to circular arcs inside $\D$.
The resulting estimate, combined with Kaplan's
criterion, yields the desired conclusion.

\par\smallskip
\begin{pf}
Since $A_\lambda$ is bounded and harmonic in $\D$,
it is the Poisson integral of its boundary
function $b_\lambda$. Thus,
\begin{equation}\label{eq-Poisson-A}
A_\lambda(re^{i\theta})
=\frac{1}{2\pi}\int_{-\pi}^{\pi}
P_r(s)b_\lambda(\theta-s)\,ds,
\end{equation}
where
\begin{equation}\label{eq-Poisson}
P_r(s)=\frac{1-r^2}{1-2r\cos s+r^2},
\qquad 0<r<1,
\end{equation}
is the Poisson kernel.

\par\smallskip
The Poisson kernel satisfies
$$
\frac{1}{2\pi}\int_{-\pi}^{\pi}P_r(s)\,ds=1,
\qquad
\int_{-\pi}^{\pi}sP_r(s)\,ds=0,
$$
where the second identity follows from the fact
that $P_r$ is an even function.
Using \eqref{eq-B}, we may write
$
b_\lambda(\theta-s)
=B_\lambda(\theta-s)+\gamma(\theta-s)/2.
$
Substituting this identity into \eqref{eq-Poisson-A}
and using the above properties of the Poisson kernel,
we obtain
\begin{equation}\label{eq-Poisson-B}
A_\lambda(re^{i\theta})-\frac{\gamma\theta}{2}
=\frac{1}{2\pi}\int_{-\pi}^{\pi}
P_r(s)B_\lambda(\theta-s)\,ds.
\end{equation}

\par\smallskip
Fix $0<r<1$ and
$\theta_1<\theta_2<\theta_1+2\pi$, and set
$\Delta=\theta_2-\theta_1$.
Applying \eqref{eq-Poisson-B} at $\theta_1$
and $\theta_2$ and subtracting, we get
\begin{align*}
&A_\lambda(re^{i\theta_2})
-A_\lambda(re^{i\theta_1})
-\frac{\gamma\Delta}{2}\\
&\quad=\frac{1}{2\pi}\int_{-\pi}^{\pi}
P_r(s)\bigl[B_\lambda(\theta_2-s)
-B_\lambda(\theta_1-s)\bigr]\,ds.
\end{align*}
Since $(\theta_2-s)-(\theta_1-s)=\Delta\in(0,2\pi)$,
Lemma~\ref{lem-drop} gives
\[
B_\lambda(\theta_2-s)-B_\lambda(\theta_1-s)\geq-\pi+\frac{\pi}{2}(1-\gamma)^2
\]
for almost every $s\in[-\pi,\pi]$, the only
possible exceptions arising from the finitely
many discontinuities of the two translated
boundary functions on this interval.
Integrating against the positive kernel
$P_r(s)/(2\pi)$, we obtain
\begin{equation}\label{eq-interior-drop}
A_\lambda(re^{i\theta_2})
-A_\lambda(re^{i\theta_1})
\geq\frac{\gamma\Delta}{2}
-\pi+\frac{\pi}{2}(1-\gamma)^2.
\end{equation}
Combining \eqref{eq-mainK} with
\eqref{eq-interior-drop} yields
$$
I_\lambda>
\left(\alpha+\frac{\gamma}{2}\right)\Delta
-\pi+\frac{\pi}{2}(1-\gamma)^2.
$$
By hypothesis,
$$
\alpha+\frac{\gamma}{2}
\geq-\frac{1+\gamma^2}{4}+\frac{\gamma}{2}
=-\frac{(1-\gamma)^2}{4},
$$
and hence
$$
I_\lambda>
-\pi+\frac{(1-\gamma)^2}{4}(2\pi-\Delta)
>-\pi.
$$
By Theorem~\ref{thm-Kaplan}, $F_\lambda$ is
close-to-convex for every $|\lambda|=1$.
Theorem~\ref{thm-stable} therefore implies that
$f$ is stable close-to-convex, which proves Theorem~\ref{thm-lensctc}.
\end{pf}

\subsection{Proof of Theorem~\ref{thm-lower}}

Recall that $\alpha^*(\gamma)$ denotes the infimum
of all $\alpha$ for which the condition
$h\in\mathcal K(\alpha)$ guarantees stable
close-to-convexity of every harmonic mapping
$f=h+\overline g\in\mathcal H$ with dilatation
$\ell_\gamma$. Theorem~\ref{thm-lensctc} gives
the upper bound
$
\alpha^*(\gamma)\leq-(1+\gamma^2)/4$. 
We now establish the lower bound in
\eqref{eq-estrella} by constructing, for each given
$\alpha<-(1+\gamma)/4$, a harmonic mapping
with dilatation $\ell_\gamma$ and analytic part
$h\in\mathcal K(\alpha)$ for which Kaplan's
criterion fails for a suitable member of the
family $F_\lambda=h-\lambda g$.

\par\smallskip
\begin{pf}
Since $\mathcal K(-1/2)\subset\mathcal K(\alpha)$
for every $\alpha<-1/2$, a counterexample for
$\alpha=-1/2$ is also a counterexample for all
$\alpha<-1/2$. Thus, it suffices to consider $-1/2\leq \alpha< - (1+\gamma)/4$.

\par\smallskip
By Theorem~\ref{thm-stable}, our aim is to construct
a function $h\in\mathcal K(\alpha)$ and to find
a parameter $|\lambda|=1$ such that the analytic
function $F_\lambda=h-\lambda g$ is not
close-to-convex, where $g$ is determined by
$g'=\ell_\gamma h'$ and $g(0)=0$.

\par\smallskip
Recall from \eqref{eq-Kaplan-identitysec3} that
the integral appearing in Kaplan's criterion
is the sum of two terms: the integral involving
the analytic part $h$ and the variation of
$A_\lambda={\rm Arg}(1-\lambda\ell_\gamma)$
along a circular arc. The latter depends only
on the prescribed dilatation $\ell_\gamma$
and on the parameter $\lambda$, and is therefore
independent of the choice of $h$. Our strategy is to first choose an arc $[y,2\pi]$
and a parameter $\lambda$ such that
$$
\alpha(2\pi-y)+b_\lambda(2\pi)-b_\lambda(y)
<-\pi,
$$
and then construct $h\in\mathcal K(\alpha)$
so that
$$
\lim_{r\to1^-}\int_y^{2\pi}
{\rm Re}\left(
1+re^{i\theta}
\frac{h''(re^{i\theta})}{h'(re^{i\theta})}
\right)d\theta
=\alpha(2\pi-y).
$$
Together, these two properties will ensure
that Kaplan's criterion fails for $F_\lambda$
when $r$ is sufficiently close to $1$.

\par\smallskip
\noindent
{\it Choice of the arc and the parameter $\lambda$.}
For $0<\varepsilon<\pi$, set
$\lambda_\varepsilon=e^{i\varepsilon}$.
Since $\lambda_\varepsilon\neq\pm1$,
$|\ell_\gamma(z)|<1$ for
$z\in\overline\D\setminus\{-1,1\}$,
and $\ell_\gamma(\pm1)=\pm1$, we have
${\rm Re}\,(1-\lambda_\varepsilon\ell_\gamma(z))
>0$ for all $z\in\overline\D$.
Therefore, $A_{\lambda_\varepsilon}$
extends continuously to $\overline\D$.

\par\smallskip
To make the boundary value
$b_{\lambda_\varepsilon}(2\pi)$ arbitrarily
close to $-\pi/2$, we let $\varepsilon\to0^+$.
Indeed, using $\ell_\gamma(1)=1$ and the identity
$
1-e^{i\varepsilon}
=2\sin(\varepsilon/2)e^{i(\varepsilon-\pi)/2},
$
we obtain
\[
b_{\lambda_\varepsilon}(2\pi)
={\rm Arg}(1-e^{i\varepsilon})
=\frac{\varepsilon-\pi}{2}.
\] 
In particular,
$$
\lim_{\varepsilon\to0^+}
b_{\lambda_\varepsilon}(2\pi)
=-\frac{\pi}{2}.
$$

On the other hand, for each fixed $y\in(0,\pi)$,
we have $|\ell_\gamma(e^{iy})|<1$.
By continuity of the principal argument
in the right half-plane and by \eqref{eq-lem-lens2},
$$
\lim_{\varepsilon\to0^+}
b_{\lambda_\varepsilon}(y)
={\rm Arg}(1-\ell_\gamma(e^{iy}))
=-{\rm Arg}(1+p(y)).
$$

\par\smallskip
By \eqref{eq-pcases},
$p(y)=\cot^\gamma(y/2)e^{i\beta}$ for $0<y<\pi$.
As $\cot^\gamma(y/2)\to+\infty$ when $y\to0^+$,
it follows that
$$
\lim_{y\to0^+}{\rm Arg}(1+p(y))=\beta.
$$
Combining these limits, we obtain
\begin{align}
&\lim_{y\to0^+}\left[
\lim_{\varepsilon\to0^+}
\Bigl(\alpha(2\pi-y)
+b_{\lambda_\varepsilon}(2\pi)
-b_{\lambda_\varepsilon}(y)\Bigr)\right]
\nonumber\\
&\qquad=
\lim_{y\to0^+}\left[
\alpha(2\pi-y)-\frac{\pi}{2}
+{\rm Arg}(1+p(y))\right]
\nonumber\\
&\qquad=2\pi\alpha-\frac{\pi}{2}+\beta
=-\pi+
2\pi\left(\alpha+\frac{1+\gamma}{4}\right)
<-\pi,
\label{eq-deltalimit}
\end{align}
where the strict inequality follows from
the assumption on $\alpha$.

\par\smallskip
By \eqref{eq-deltalimit}, choosing first $y\in(0,\pi)$
sufficiently small and then
$\varepsilon\in(0,\pi)$ sufficiently small
for this fixed $y$, we obtain, with
$\lambda=\lambda_\varepsilon$,
\begin{equation}\label{eq-lower}
\alpha(2\pi-y)+b_\lambda(2\pi)-b_\lambda(y)
<-\pi.
\end{equation}
Notice that both $y$ and $\lambda$ have been
chosen independently of $h$.

\par\smallskip
\noindent
{\it Construction of the analytic part $h$.}
Having fixed $y$ and $\lambda$, we now construct
a function $h\in\mathcal K(\alpha)$ for which
the contribution of the analytic part to
Kaplan's integral \eqref{eq-Kaplan-identitysec3}  approaches its lower bound
$\alpha(2\pi-y)$ as $r\to1^-$.

\par\smallskip
To this end, recall the function $\psi_\alpha$
defined by \eqref{eq-psialpha}, which satisfies \eqref{eq-psialphaproperty}.
The real part of the second term in the right hand side of \eqref{eq-psialphaproperty}
is a positive multiple of the Poisson kernel,
whose mass concentrates at the boundary point
$1$ as $|z|\to1^-$.

\par\smallskip
We rotate $\psi_\alpha$ so that this mass
concentrates at a point outside the arc
of integration fixed in the previous step. More precisely, choose
$\tau_0\in(0,y)$, set $\eta=e^{-i\tau_0}$,
and define, for $z\in\D$, 
$
h(z)=\overline\eta\,\psi_\alpha(\eta z).
$
The invariance of $\mathcal K(\alpha)$ under
normalized rotations ensures that
$h\in\mathcal K(\alpha)$. Moreover,
$$
1+z\frac{h''(z)}{h'(z)}
=\alpha+(1-\alpha)\frac{1+\eta z}{1-\eta z}.
$$
Thus, for $z=re^{i\theta}$,
\begin{equation}\label{eq-extremal-Poisson}
{\rm Re}\left(
1+z\frac{h''(z)}{h'(z)}
\right)
=\alpha+(1-\alpha)P_r(\theta-\tau_0),
\end{equation}
where $P_r$ is the Poisson kernel defined
in \eqref{eq-Poisson}.

\par\smallskip
The choice $\tau_0\in(0,y)$ ensures that
the interval $[y-\tau_0,2\pi-\tau_0]$
is a compact subset of $(0,2\pi)$.
It follows directly from \eqref{eq-Poisson}
that $P_r(t)\to0$ as $r\to1^-$ uniformly
on compact subsets of $(0,2\pi)$.
Consequently, $P_r(\theta-\tau_0)\to0$
uniformly for $\theta\in[y,2\pi]$.
Integrating \eqref{eq-extremal-Poisson} over
this interval and letting $r\to1^-$, we obtain
$$
\lim_{r\to1^-}\int_y^{2\pi}
{\rm Re}\left(
1+re^{i\theta}
\frac{h''(re^{i\theta})}{h'(re^{i\theta})}
\right)d\theta
=\alpha(2\pi-y).
$$

\par\smallskip
With $\gamma$, $\alpha$, $y$, $\lambda$, and $h$
chosen as above, we now construct a harmonic
mapping with dilatation $\ell_\gamma$ and
analytic part $h\in\mathcal K(\alpha)$ that
is not stable close-to-convex.
Let $g$ be the analytic function in $\D$
defined by $g'(z)=\ell_\gamma(\zeta)h'(\zeta)$, $g(0)=0$,
and set $f=h+\overline g$.

\par\smallskip
By construction, $h(0)=g(0)=0$, $h'(0)=1$,
and
$
J_f=|h'|^2-|g'|^2
=|h'|^2(1-|\ell_\gamma|^2)>0
\quad\text{in }\D.
$
Thus, $f\in\mathcal H$, its analytic part belongs
to $\mathcal K(\alpha)$, and its dilatation
is precisely $\ell_\gamma$.

\par\smallskip
It remains to show that $f$ is not stable
close-to-convex. Applying
\eqref{eq-Kaplan-identitysec3} with
$\theta_1=y$ and $\theta_2=2\pi$, and using
the continuity of $A_\lambda$ on $\overline\D$
together with the limit established above
for the contribution of the analytic part,
we obtain
$
\lim_{r\to1^-}I_\lambda
=\alpha(2\pi-y)+b_\lambda(2\pi)-b_\lambda(y)
<-\pi,
$
where the inequality follows from \eqref{eq-lower}.
Therefore, $I_\lambda<-\pi$ for $r$ sufficiently
close to $1$. By Theorem~\ref{thm-Kaplan},
$F_\lambda=h-\lambda g$ is not close-to-convex,
and Theorem~\ref{thm-stable} implies that
$f$ is not stable close-to-convex. This ends the proof of Theorem~\ref{thm-lower}.
\end{pf}

\section*{AI disclosure} 
The authors used Claude Opus 5.5 (Anthropic) to assist
with the verification and development of some proofs. ChatGPT (OpenAI) was also
used for editorial purposes.

\end{document}